\documentclass[10pt,reqno]{amsart}
\usepackage{amsfonts}
\usepackage{amssymb,latexsym}
\usepackage{amsmath}
\usepackage{amsthm}
\usepackage{amssymb}
\usepackage{enumerate}
\usepackage{hyperref}
\usepackage{xcolor}

\usepackage{array}
\usepackage{delarray}
\usepackage{amsthm}
\usepackage{mathtools}
\usepackage{hyperref}

\usepackage{cleveref}

\numberwithin{equation}{section}
\newtheorem{theorem}{Theorem}[section]
\newtheorem{lemma}[theorem]{Lemma}
\newtheorem{remark}[theorem]{Remark}

\newtheorem{proposition}[theorem]{Proposition}
\newtheorem{corollary}[theorem]{Corollary}

\def\XXint#1#2#3{{\setbox0=\hbox{$#1{#2#3}{\int}$ }
\vcenter{\hbox{$#2#3$ }}\kern-.6\wd0}}

\newcommand{\R}{{\mathbb R}}

\newcommand{\Si}{\Sigma}

\newcommand{\Graph}{\operatorname{Graph}}

\newcommand{\norm}[1]{\lVert #1\rVert}
\newcommand{\abs}[1]{\lvert #1\rvert}
\newcommand{\dd}{\,d}
\newcommand{\cN}{\mathcal N}

\newcommand{\ip}[2]{\langle #1,#2\rangle}
\allowdisplaybreaks[2]
\newcommand{\dist}{\operatorname{dist}}
\newcommand{\supp}{\operatorname{supp}}

\newcommand{\ind}{\operatorname{index}}

\title[Ancient flows with integrable distance]{Ancient mean curvature flows with integrable distance to a minimal hypersurface}

\author{Jiuzhou Huang}
\address{JH: School of Mathematics and Statistics, Nanjing University of Science and Technology, Nanjing, 210094, People's Republic of China}
\email{jzhuang@njust.edu.cn}

\date{}
 
\begin{document}
\allowdisplaybreaks

\begin{abstract}
    In this paper, we classify properly embedded ancient mean curvature flows which converge locally smoothly with multiplicity one to a minimal hypersurface of finite total curvature and uniformly separated ends in $\mathbb R^{n+1}$. More precisely, we show that if the spacetime integral of the distance from the proper embedded ancient mean curvature flow to a minimal hypersurface of finite total curvature and uniformly separated ends is finite, then the ancient flow must be an entire graph over the minimal hypersurface when time is sufficiently negative and belongs to (up to a time translation) the family constructed in \cite{CHL25}.
\end{abstract}

\maketitle
\section{Introduction}
A smooth family of embedded hypersurfaces $M_t\subset\mathbb{R}^{n+1}$ evolves by \textit{mean curvature flow} (MCF) if 
\begin{equation}
     F_t=-  H \nu
\end{equation}
where  $F$ is the position vector of $M_t$ and $H$, $\nu$ are the mean curvature and the outward pointing unit normal of $M_t$ at $F$, respectively. In this paper, we use $\mathbf H=\Delta_{M_t}X=-H\nu$ to denote the mean curvature vector of $M_t$. $M_t$ is called \textit{ancient} if its existence time contains $(-\infty,T)$ for some $T>-\infty$.

Ancient MCFs played a fundamental role in understanding the singularities of MCF since parabolic blow-up limits at singularities of a MCF is ancient. Intensive studies for the classifications of ancient MCF appeared in the last decade under various conditions. See \cite{DHS, ADS19, ADS20, BC19, BC21, CHH22, CHHW, CDDHN25, CHH24, CHH23, CCMS20, CCS23, DH22, CDZ25, CDZ26, BLpop, BLclass} for related results. These classifications have important applications in the proof of the Mean-convex neighborhood conjecture \cite{CHH22, CHHW, BLpop, BLclass} and Huisken's generic conjecture \cite{CCS23, CCMS20, CCMS24D, CMS25} (up to dimension 5). This motivates us to study the classification of ancient MCFs that converge to a minimal hypersurface as $t\to-\infty$. 

Choi and Mantoulidis \cite{CM22} constructed an $I$-parameter family of ancient flows converging to a closed minimal submanifold $\Sigma$ in a Riemannian manifold $(\bar M,\bar g)$ using the unstable eigen-functions of the Jacobi operator $L$ of $\Sigma$. Here, $I$ is the Morse index of $L$. They also showed that any ancient MCF uniformly close to $\Sigma$ in measure with
\begin{equation}\label{eq:intro-integral g}
    \int_{-\infty}^0 \dist_{\bar g}(M_t,\Sigma)dt<\infty
\end{equation}
must (up to a time translation) belong to the $I$-parameter family flows they constructed. Here $\dist_{\bar g}$ denote the supremum distance in ambient space (see Theorem 1.7 and Theorem 5.2 of \cite{CM22}).

For curve shortening flow, Angenent-You \cite{AY} constructed a family of ancient (compact and non-compact) curve shortening flow converging to several parallel lines.  Recently, Choi-Seo-Su-Zhao \cite{CSSZ26} classified ancient smooth curve shortening flows embedded in $\mathbb R^2$ with finite entropy. Their classification also applies to flows of uniformly bounded total curvature. For ancient MCF in $\mathbb R^{n+1}$ with $n\geq 2$, Marmor-Payne \cite{MP21} constructed ancient mean convex graphical \textit{mean convex} flows converging uniformly from one-side to an unstable  minimal hypersurface $\Sigma$ which periodicity or asymptotical flatness. They also constructed an eternal flow from the catenoid, called the reapernoid, and proved an asymptotic uniqueness theorem up to scaling. Recently, Mramor \cite{M} gives a classification result for eternal strictly mean convex MCF in $\mathbb R^3$ of finite total curvature. Choi-Huang-Lee \cite{CHL25} constructed $I$-parameter family of ancient flows converging exponentially in space and time to a complete non compact unstable minimal hypersurface $\Sigma$ ion $\mathbb R^{n+1}$ with finite total curvature (see also \cite{Han26}). Their estimates imply finite total curvature and finite mass drop. The family also contains ancient mean convex flows on each side of $\Sigma$. 

Based on the constructions in \cite{CHL25}, a natural question is when an ancient flow from a minimal hypersurface in $\mathbb R^{n+1}$ belongs to the family constructed there. In\cite {CHL25}, the author asked this question for entire graphical flows over $\Sigma$ with exponential decay in time and space. In this paper, we prove entire graphicality and classification of the ancient MCF from a minimal hypersurface under local smooth convergence with multiplicity one and the spacetime integrability condition
\begin{equation}\label{eq:intro-integral}
    \int_{-\infty}^0\int_{M_t}\dist_{\mathbb R^{n+1}}(x,\Sigma)d\mathcal H^n(x) dt<\infty.
\end{equation}
More precisely, we prove
\begin{theorem}[Classification under spacetime integrability]\label{thm:main}
Let $n\ge2$ and let $\Sigma\subset\R^{n+1}$ be a connected, complete, two-sided, properly embedded minimal hypersurface with finite total curvature. Assume that distinct truncated ends are
uniformly separated, as in \eqref{eq:sep}, and denote $I=\ind(\Sigma)$.
Let $\{M_t\}_{t<0}$ be a proper smooth ancient embedded mean curvature
flow converging locally smoothly to $\Sigma$ with multiplicity one.
If \eqref{eq:intro-integral} holds, then there is $T<0$ with the following
properties.
\begin{enumerate}
\item For every $t\le T$, the entire hypersurface is a normal graph
$M_t=\Graph_\Sigma u(t)$, and
\[
 \norm{u(t)}_{C^k(\Sigma)}\longrightarrow0\qquad(t\to-\infty)
\]
for every fixed $k\ge0$.
\item If $I=0$, then $M_t=\Sigma$ for $t\le T$. If $I>0$, let
$\lambda_I<0$ be the largest negative $L^2$ eigenvalue of the Jacobi operator
$L=\Delta_\Sigma+|A_\Sigma|^2$, and let $P_+$ be the spectral projection onto the unstable eigen-subspace. Then
\begin{equation}\label{eq:main-time-decay}
 \norm{u(t)}_{C^k(\Sigma)}+\norm{u(t)}_{L^2(\Sigma)}
 \le C_k e^{-\lambda_I(t-T)}\qquad(t\le T).
\end{equation}
Every nonstationary solution also satisfies
\[
 \norm{(1-P_+)u(t)}_{L^2(\Sigma)}=o\bigl(\norm{P_+u(t)}_{L^2(\Sigma)}\bigr).
\]
\item Assume $I>0$. After decreasing $T$, there is a sufficiently small parameter
$a\in\R^I$ in the Choi-Huang-Lee family $\{M_t^{\mathbf{a}}\}$ of
\cite[Theorem~4.4]{CHL25} such that
\begin{equation}\label{eq:main-classification}
 M_{T+\tau}=M_\tau^{\mathbf a}\qquad(\tau\le0).
\end{equation}
\end{enumerate}
\end{theorem}
Let 
$$\mathcal M:=\{(x,t)\in\mathbb R^{n+1}\times \mathbb R_-|x\in M_t\}$$ 
be the spacetime track of $M_t$. $\{M_t\}_{t\leq 0}$ is called proper if for any compact set $K\subset \mathbb R^{n+1}\times \mathbb R_-$, $K\cap \mathcal M$ is compact. $M_t$ converges to $\Sigma$ locally smoothly means that there exists a smooth function $R:\mathbb R_-\to \mathbb R_+$ and some smooth function $u:\Sigma\times (-\infty,0]\to\mathbb R$, such that $\lim_{t\to-\infty}R(t)=\infty$, and
\begin{equation}\label{eq:local con}
\begin{aligned}
   M_t\supset\Graph_{\Sigma\cap B_{R(t)}(O)}u(\cdot, t),\qquad  M_t\cap B_{R(t)}(O)\subset \Graph_\Sigma u(\cdot,t),\\
    \|u(\cdot, t)\|_{C^k(\Sigma\cap B_{R(t)}(O))}\leq C_kR(t)^{-1},\quad k\geq 0.
\end{aligned}
\end{equation}
The uniform separation of the truncated ends means that there exists $d*>0$ such that for any two closed ends $\Si_i,\Sigma_j$ of $\Sigma$, there holds
\begin{equation*}\tag{SEP}\label{eq:sep}
 \dist_{\R^{n+1}}(\Sigma_i,\Sigma_j)\ge d_*>0\qquad(i\ne j),
\end{equation*}
after enlarging the compact core.

We note that any complete two-sided, properly embedded minimal hypersurface with finite total curvature in $\mathbb R^{3}$ must be uniformly separated by maximum principle at infinity in $\mathbb R^3$ (see page 45 of\cite{O97} and \cite{MR08}). Thus we get the following corollary.
\begin{corollary}\label{cor:three-dimensional}
For $n=2$, Theorem~\ref{thm:main} holds without assuming
\eqref{eq:sep}.
\end{corollary}
\begin{proof}
Note that, since $\Sigma$ is embedded, any two distinct closed ends $\Sigma_i,\Sigma_j$ of $\Sigma$ have nonempty compact boundaries and are disjoint proper minimal surfaces. By the maximum principle at
infinity \cite[Theorem~5.1]{MR08},
\[
 \dist(\Sigma_i,\Sigma_j)=\min\{\dist(\Sigma_i,\partial \Sigma_j),
                              \dist(\Sigma_j,\partial \Sigma_i)\}.
\]
Both distances on the right are positive, because one set is compact
and the other is closed and disjoint from it. Since $\Sigma$ has finitely many
ends, \eqref{eq:sep} follows.
\end{proof}

To prove Theorem \ref{thm:main}, we first using the clearing out estimate in Lemma \eqref{lem:thinness} and \eqref{eq:intro-integral} to get the global closeness of $\{M_t\}_{t\leq T}$ to $\Sigma$ when $T<0$ is sufficiently negative. Then we prove the entire graphicality of $M_t$ over $\Sigma$ with uniform small $C^k$ norm for $t\leq T$ if $T\ll0$ is sufficiently negative.
\begin{theorem}\label{thm:intro-geometric}
Suppose the hypotheses of Theorem~\ref{thm:main} is satisfied, then
\begin{equation}\label{eq:intro-uniform-thinness}
 \sup_{x\in M_t}\dist(x,\Sigma)\longrightarrow0
 \qquad(t\to-\infty),
\end{equation}
and $\{M_t\}_{t\leq T}$ is an entire normal
graph over $\Sigma$ for all sufficiently negative $t$, and its global
$C^k$ graph norm tends to zero for every fixed $k$.
\end{theorem}

Then, we can use \eqref{eq:intro-integral} and the spectral
differential inequalities to prove the
positive-mode dominance and exponential decay of the solutions in Theorem \ref{thm:main}. After this, we show that any solution in Theorem \ref{thm:main} can be identified with the solution constructed in \cite{CHL25} up to a time translation and finish the classifications.


We remark that Theorem \ref{thm:main} can be seen as a generalization of Choi-Mantoulidis \cite{CM22}'s classification of closed ancient MCFs from a closed minimal surface to non-compact case (in $\mathbb R^{n+1})$. Condition \eqref{eq:intro-integral} corresponds to \eqref{eq:intro-integral g} in \cite{CM22}, and local smooth convergence corresponds to the closeness in measure condition in \cite{CM22}. For related results in mean curvature flow with free boundary, we refer the readers to \cite{EHIZ22, BL22, BL23, BBC24, BF26}.

The paper is organized as follows. In Section \ref{sec:background}, we list some basic facts about minimal hypersurfaces in $\mathbb{R}^{n+1}$ with finite total curvature and the ancient solutions constructed in \cite{CHL25}. These facts are the setup for our analysis of the solutions. In Section~\ref{sec:graph}, we prove the entire graphicality of the solutions in Theorem \ref{thm:main} by a comparison argument. Then, we show the positive mode of the solution will dominant and the ancient profile function has exponential decay in Section \ref{sec:exp dec}. Then we prove that these solutions can be identified with the solution constructed in \cite{CHL25} up to a time translation and finish the 
proof of Theorem~\ref{thm:main} in Section~\ref{sec:completion}.

\section{Preliminaries}\label{sec:background}

\subsection{Minimal hypersurfaces with finite total curvature}\label{subsec:geometric-setting}

Throughout the paper, $\Sigma$ is a connected, complete,
two-sided, properly embedded minimal hypersurface in $\R^{n+1}$ ($n\ge2$) with finite total curvature. That is,
\begin{equation}\label{eq:ftc}
 \int_\Sigma |A_\Sigma|^n\dd\mu_\Sigma<\infty.
\end{equation}
Let $$L=\Delta_\Sigma+|A_\Sigma|^2$$ be the Jacobi operator of $\Sigma$. $\lambda\in\mathbb R$ is called an eigen-value of $L$ with eigen-function $f$ if there exists some $f\in C^\infty(\Sigma)\setminus\{0\}$ such that 
$$Lf=-\lambda f.$$ 
The $Index(\Sigma)$ of $L$ is defined to be 
$$Index(\Sigma):=\lim_{R\to \infty}Index(B_R(O)\cap \Si),
$$ where the index of the right hand side is taken with Dirichlet condition.

The quadratic form of $L$ is defined to be
\begin{align*}
    Q(u,u):=\int_\Si |\nabla u|^2-|A|^2u^2d\mu_{\Sigma}.
\end{align*}
$\Sigma$ is called stable if $Q(u,u)\geq 0$ for $u\in C_c^\infty(\Si)$. Otherwise, $\Sigma$ is called unstable.

When $\Sigma$ is stable, \cite{SZ} showed that any two-sided complete stable minimal hypersurface in $\mathbb R^{n+1}$ with finite total curvature must be a hyperplane. When $\Sigma$ is unstable, we have the following theorem (see \cite{F,Li,Schoen83, Tysk89, CHL25}) under the condition \eqref{eq:ftc}.
\begin{theorem}\label{thm:pre}
    Let $\Si$ be an unstable two-sided minimal hypersurface in $\mathbb{R}^{n+1}$ with finite total curvature $\int_\Si|A|^n\,d\mu_\Si$. Then we have 
    
    (1) The index $I:=\ind(\Si)$ of $\Si$ is finite and there is a finite dimensional subspace $E_+$ of $L^2(\Si)$ having orthonormal basis $\phi_1,\cdots,\phi_I$ consisting of eigen-functions with eigenvalues $\lambda_1,\cdots,\lambda_I$ respectively (we count $\lambda_i$ with multiplicity here). Each $\lambda_i$ is negative and $Q(u,u)\geq 0$ for $u\in C_0^\infty(\Si)\cap E_+^\bot$. Moreover, $dim E_+=Ind(\Si)$.

    (2) $\Sigma$ has finitely many ends $\{\Sigma_j\}_{j=1,\cdots,m}$ which are regular. That is, there exists compact set $K\subset \mathbb R^{n+1}$ such that for each end $\Sigma_j$, $\Sigma_j\setminus K$
outside a compact set has the form
\[
 \Sigma_j=\{(y,f_j(y)):y\in \Pi_j,\ |y|> R_0\}
\]
where $\Pi_j$ is an affine hyperplane with coordinates $y$, $R_0=R_0(\Sigma)>0$, $f_j:\Pi_j\setminus B^n_{R_0}\to \mathbb R$ is a smooth function which can be written as
\begin{equation}\label{eq:end-two}
 f_j(y)=a_j\log|y|+b_j+\frac{c_{j1}y_1+c_{j2}y_2}{|y|^2}+O(|y|^{-2}) \text{ for some constants }a_j,b_j,c_{j1},c_{j2} \text{ if }n=2, 
\end{equation}
and
\begin{equation}\label{eq:end-high}
 |f_j(y)|+|y||Df_j(y)|+|y|^2|D^2f_j(y)|\le C|y|^{2-n} \text{ if }n\geq 3.
\end{equation}
\end{theorem}
\begin{remark}
    Note that the higher derivative estimates of $f_j$ follows from elliptic regularity (for minimal surface equations).
\end{remark}

The inequality in Theorem~\ref{thm:pre}\textup{(1)}
extends to $z\in H^1(\Sigma)\cap E_+^\perp$. Indeed,
$ Q(z,\phi_i)=\lambda_i\langle z,\phi_i\rangle=0$.
If $Q(z,z)<0$, then $ Q$ is negative definite on
$E_+\oplus\R z$. Since $|A_\Sigma|$ is bounded, $ Q$ is continuous
on $H^1(\Sigma)$. Approximating a basis by functions in $C_c^\infty(\Sigma)$
would contradict $\ind(\Sigma)=I$.
When $\Si$ is unstable, we write its finite distinct negative $L^2$ eigenvalues as
\begin{equation}\label{eq:positive-space}
 \lambda_1'<\cdots<\lambda_J'<0,\qquad
\end{equation}
We define
\begin{align*}
    E_j=span\{\phi\in H^2(\Sigma)|L\phi=-\lambda_j'\phi\}
\end{align*}
Thus, $I=\sum_j\dim E_j$. We also write $\lambda_I=\lambda_J'$ be the largest negative eigenvalue of $L$. Let $P_+$ be the orthogonal projection onto $E_+$ and $P_j$ the projection onto $E_j$ defined by
\begin{equation}
    P_+f=\sum_{i=1}^I\langle f,\phi_i\rangle_{L^2} \phi_i\quad P_jf=\sum_{\lambda_i=\lambda_j'}\langle f,\phi_i\rangle_{L^2} \phi_i,\quad f\in L^2(\Sigma).
\end{equation}


From \eqref{eq:end-two}, \eqref{eq:end-high}, we know that each end $\Sigma_j$ is asymptotically flat, and the metric on $\Sigma$ is uniformly equivalent to the Euclidean metric. Thus, we can apply uniform local elliptic and parabolic estimates  on $\Sigma$ to show that each eigenfunction $\phi_i\in C^\infty(\Sigma)$. It is proved in \cite[Section~3]{CHL25} that eigen-functions of $L$ (and their derivatives) with negative eigenvalues decay
exponentially on the regular ends $\Sigma_j$. In particular, every $\phi\in E_+$
satisfies
\begin{equation}\label{eq:eigen-integrable}
 \phi,\nabla\phi\in L^1(\Sigma),\qquad \phi\in H^m(\Sigma)
 \quad(m\ge0).
\end{equation}

\subsection{Ancient MCF constructed in \cite{CHL25}}\label{subsec:chl}
Fix a global unit normal $\nu_\Sigma$ on $\Sigma$ and write
\[
 \Graph_\Sigma u=\{x+u(x)\nu_\Sigma(x):x\in\Sigma\},\qquad
\]
for a normal graph over $\Sigma$. $u$ is called the profile function of $\Graph_u$. The mean curvature flow equation for a small normal graph is
\begin{equation}\label{eq:quasilinear}
 u_t=Lu+\cN(u).
\end{equation}
The remainder $\cN$ is smooth in
$(u,\nabla u,\nabla^2u)$ and vanishes to second order at
$(u,\nabla u,\nabla^2u)=0$. Note that, $\cN$ is linear in $\nabla^2u$,
with coefficients depending on $u,\nabla u$; see
\cite[Section~2.2 and Lemma~4.1]{CHL25}.

Suppose $I>0$. For each
$\mathbf a=(a_1,\ldots,a_I)\in B^I_\rho(0)\subset\R^I$,
where $\rho>0$ is sufficiently small, Choi-Huang-Lee
(CHL)~\cite[Theorem~4.4]{CHL25} construct functions
$u_{\mathbf a}^{(1)},\ldots,u_{\mathbf a}^{(J)}$ on
$\Sigma\times(-\infty,0]$. Each partial sum
\[
 V_{\mathbf a}^{(i)}:=\sum_{k=1}^i u_{\mathbf a}^{(k)}
 \qquad(1\le i\le J)
\]
solves \eqref{eq:quasilinear}. We set $V_{\mathbf a}^{(0)}=0$ and
write $V_{\mathbf a}:=V_{\mathbf a}^{(J)}$ for the full sum.
Thus the CHL flow with parameter $\mathbf a$ is
$\{\Graph_\Sigma V_{\mathbf a}(t)\}_{t\le0}$.

The coefficient $a_m$ prescribes the asymptotic behavior of the
$i$th summand when $\lambda_m=\lambda'_i$. More precisely, by
\cite[Theorem~4.4]{CHL25},
\[
 \lim_{t\to-\infty}e^{\lambda'_it}
 \langle u_{\mathbf a}^{(i)}(t),\phi_m\rangle_{L^2}=a_m
 \qquad(\lambda_m=\lambda'_i).
\]
For every $\mathbf a=(a_1,\ldots,a_I)\in\R^I$, define
\[
 f_{\mathbf a}:=\sum_{m=1}^I a_m\phi_m,\qquad
 P_i f_{\mathbf a}=\sum_{\lambda_m=\lambda'_i}a_m\phi_m\in E_i.
\]
Thus $\mathbf a\mapsto f_{\mathbf a}$ is a linear isometry, with
$f_{\mathbf a-\mathbf b}=f_{\mathbf a}-f_{\mathbf b}$ and
$\|f_{\mathbf a-\mathbf b}\|_2=|\mathbf a-\mathbf b|$.


\section{Entire graphicality}\label{sec:graph}
\subsection{A global thinness estimate}\label{sec:thinness}

Suppose $\Sigma$ and $M_t$ are the minimal hypersurfaces and MCF given in Theorem \ref{thm:main}, define
\begin{equation}\label{eq:distance-tail}
 D(t)=\int_{M_t}\dist(x,\Sigma)\,d\mathcal H^n(x),
 \qquad
 \mathcal E(t)=\int_{-\infty}^{t}D(\tau)\,d\tau.
\end{equation}
By the assumption \eqref{eq:intro-integral}, $\mathcal E(t)$ finite and
non-decreasing, with $\lim_{t\to-\infty}\mathcal E(t)=0$. We first show the global closeness of the flow to the minimal hypersurface satisfying \eqref{eq:intro-integral} by using clearing out estimate.

\begin{lemma}[Global thinness]\label{lem:thinness}
There is $T_0<0$ sufficiently negative, and a dimensional constant $C_n$ such that
\begin{equation}\label{eq:global-thinness}
 \sup_{x\in M_t}\dist(x,\Sigma)
 \le C_n\mathcal E(t)^{1/(n+3)}
 \qquad(t\le T_0).
\end{equation}
\end{lemma}

\begin{proof}
Fix $t_0<0$ and choose $p\in M_{t_0}$ with $d=\dist(p,\Sigma)>0$ (if no such $p$ exists, then $M_{t_0}=\Sigma$, we are done).
Let $r=d/2$. Let $0<\alpha<\beta$ and $\eta>0$ be the dimensional
constants in \cite[Theorem~3.1]{ES92}.
For each $\tau\in[t_0-\beta r^2,t_0-\alpha r^2]$,
we use the cutoff
\[
 f(x,t)=\bigl(r^2-|x-p|^2-(2n+1)(t-\tau)\bigr)_+^3,\quad x\in \mathbb R^{n+1},
 \qquad \tau\le t\le t_0.
\]
Since $M_t$ has proper spacetime track $\mathcal M$, $f$ also has compact support on $\mathcal M$. We can 
 apply the argument of Step 1 in the proof of Theorem 3.1 in \cite{ES92} to show that 
$\mathcal H^n(M_\tau\cap B_r(p))\le\eta r^n$ would imply
$M_{t_0}\cap B_{r/2}(p)=\varnothing$, contrary to $p\in M_{t_0}$. Thus
\begin{equation}\label{eq:clearing-out-lower}
 \mathcal H^n(M_\tau\cap B_r(p))\ge\eta r^n,
 \qquad t_0-\beta r^2\le\tau\le t_0-\alpha r^2.
\end{equation}
Since $\dist(x,\Sigma)\ge d/2$ on $B_r(p)$,
\begin{align*}
 \mathcal E(t_0)&\ge\int_{t_0-\beta r^2}^{t_0-\alpha r^2}
       \int_{M_\tau\cap B_r(p)}\dist(x,\Sigma)\,d\mathcal H^n(x)\,d\tau\\
 &\ge\frac d2\eta r^n(\beta-\alpha)r^2=c_nd^{n+3}.
\end{align*}
We can take the supremum for $p\in M_{t_0}$ to obtain \eqref{eq:global-thinness}.
\end{proof}


\subsection{Graphicality by comparison}
\label{sec:forced}
Fix an end $\Sigma_j=\{(y,f(y)):|y|\ge R_0\}$ in coordinates
$(y,z)\in\R^n\times\R$. For $R>R_0$ and $a>0$, let
\[
 N_t:=M_t\cap\{(y,z):|y|\ge R,\ |z-f(y)|<a\}.
\]
In Proposition~\ref{prop:global-graph} we choose $a$ small and $R$ large
so that, for sufficiently negative $t$, $N_t$ has boundary only at
$|y|=R$. By local smooth convergence with multiplicity one, we know that $N_t$ is near $\{|y|=R\}$ for $t\leq t(R)$. We extend that graph across $|y|\le R$
by a smooth function $g(\cdot,t)$ and set
\[
 \widehat N_t:=N_t\cup\{(y,g(y,t)):|y|\le R\}.
\]
The cap removes the boundary and introduces a vertical forcing term
$F$ supported in $|y|<R$. To prove that $\widehat N_t$ is a graph,
we compare it with an entire graph $v_s$ evolving with the same forcing
from a smooth extension $f_0$ of $f$ at time $s$.


Now, we construct the function $v_s$. We write $\mathbb R^{n+1}=\mathbb R^n\times \mathbb R=\{(y,z)|y\in\R^n,z\in\R\}$. For a given interval $[s, T]\subset\mathbb R_-$, suppose $F:\mathbb R^n\times \mathbb [s,T]\to \mathbb R$ is a smooth function, which has compact spatial support, uniformly for $t\in[s,T]$ Moreover, we assume that all derivatives of $F$ are bounded on $\mathbb R^n\times[s,T]$. 
\begin{lemma}[Auxiliary entire graphs]\label{lem:auxiliary-entire-graphs}
Let $f_0\in C^\infty(\R^n)$ satisfy
\[
 \sup_{\R^n}|D^j f_0|<\infty \qquad\text{for every integer }j\geq1.
\]
Then, the initial value problem
\begin{equation}\label{eq:auxiliary-ivp}
 \begin{cases}
  \partial_t v_s=\mathcal A^{ij}(Dv_s)(v_s)_{ij}+F(y,t),
       & (y,t)\in\R^n\times(s,T],\\
  v_s(y,s)=f_0(y),&y\in\R^n,
 \end{cases}
 \qquad
 \mathcal A(p):=I-\dfrac{p\otimes p}{1+|p|^2},
\end{equation}
has a smooth solution $v_s$ such that the difference $v_s-f_0$, the time derivative $(v_s)_t$,
and every positive-order spatial derivative of $v_s$ are bounded on
$\R^n\times[s,T]$. Moreover,
\begin{equation}\label{eq:auxiliary-gradient-bound}
 \norm{Dv_s(\cdot,t)}_{L^\infty}
 \leq C(\norm{Df_0}_{L^\infty}
       +\int_s^t\norm{D_yF(\cdot,\tau)}_{L^\infty}\,d\tau).
\end{equation}
The bounds may depend on $s,T$ and the data $f_0$.
\end{lemma}

\begin{proof}
Choose $\chi\in C_c^\infty(B_2)$ with $\chi=1$ on $B_1^n$. Since $F(\cdot,t)$ has uniform compact support for $t\in [s,T]$, we can choose $L$ sufficiently large, so that $\supp(F(\cdot,t))\subset B_{L}^n$ for $t\in [s,T]$. Let
\[
 f_{0,L}(y)
 =\chi(y/L)f_0(y).
\]
Then $f_{0,L}=f_0$ on $B_L^n$ and $f_{0,L}=0$
outside $B_{2L}^n$. We extend $f_{0,L}$ periodically
from $[-2L,2L]^n$ to the flat torus
$\mathbb T_{4L}^n=\R^n/(4L\mathbb Z)^n$.
Then we have \begin{equation}\label{eq:periodic-data-bounds}
 \sup_L\|D^j f_{0,L}\|_\infty<\infty.
\end{equation}
As $F(\cdot, t)$ has compact spatial support contained in $B_{L}^n$,
its periodic extension $F_L$ agrees with $F$
on $B_L^n\times[s,T]$ for all sufficiently large $L$. Moreover, all derivatives of $F_L$ are bounded independently
of $L$. 

On $\mathbb T_{4L}^n$, consider the initial value problem
\begin{equation}\label{eq:periodic-auxiliary-problem}
 \begin{cases}
 (v_L)_t=\mathcal A^{ij}(Dv_L)(v_L)_{ij}+F_L,\quad (y,t)\in \mathbb T_{4L}^n\times (s,T],\\
 v_L(\cdot,s)=f_{0,L},\quad y\in\mathbb T_{4L}^n.
 \end{cases}
\end{equation}
Short time existence of $v_L$ follows from standard quasi-linear parabolic theory. Next, we establish the a prior estimates for $v_L$ on $\mathbb T_{4L}^n\times [s,T]$ independent of $L$. Let
\[
 b_L^{k,ij}=
 \frac{\partial\mathcal A^{ij}}{\partial p_k}(Dv_L).
\]
Differentiating \eqref{eq:periodic-auxiliary-problem} with respect to $y_m$ yields
\[
 \begin{aligned}
 (\partial_t-\mathcal A^{ij}(Dv_L)\partial_{ij})(v_L)_m=b_L^{k,ij}(v_L)_{ij}(v_L)_{km}+(F_L)_m.
 \end{aligned}
\]
The maximum principle implies
\begin{equation}\label{eq:periodic-gradient-estimate}
 \begin{aligned}
 \|(v_L)_m(t)\|_\infty
 &\le \|(v_L)_m(s)\|_\infty
      +\int_s^t\|(F_L)_m(\tau)\|_\infty\,d\tau\le C_{s,T}.
 \end{aligned}
\end{equation}
This estimates for $m=1,2\cdots, n$ implies the gradient estimate for $v_L$ in dependent of $L$. 
In particular,
\begin{equation}\label{eq:periodic-uniform-parabolicity}
 \lambda I\le\mathcal A(Dv_L)\le I,
 \qquad
 \lambda=(1+C_{s,T}^2)^{-1}>0.
\end{equation}


By standard theory for quasi-linear parabolic equations, we get an uniform $C^k$ estimates for $v_L$ independent of $L$. By Arzela-Ascoli theorem and a diagonal argument, we have
a sequence $L_j\to\infty$ and a smooth function
$v_s$ such that
\[
 v_{L_j}\longrightarrow v_s
 \quad\text{in }C^\infty_{\mathrm{loc}}
 (\R^n\times[s,T]).
\]
Since $F_{L_j}\to F$ on $\hat K\times [s,T]$, $f_{0,L}\to f_0$ for every compact set $\hat K\subset\mathbb R^n$. Let $L_j\to\infty$ in \eqref{eq:periodic-auxiliary-problem}, we know that $v_s$ solves \eqref{eq:auxiliary-ivp}.
The estimates for $v_s$ follows from the uniform estimates for $v_L$
\end{proof}

We now study the height difference $Q=z-v_s(y,t)$ directly on
$\widehat N_t$, without assuming that $\widehat N_t$ is graphical.
The following calculation applies to any smooth hypersurface moving
with the same forcing as the comparison graph.
\begin{lemma}[Evolution of the comparison height]\label{lem:comparison-height}
Let $\hat N_t$ be a smooth hypersurface in $\mathbb R^{n+1}$ moving with normal velocity
\[
 V^\perp=\mathbf H+(F(y,t)e_{n+1})^\perp,
\]
and $v_s$ be a solution as in Lemma \ref{lem:auxiliary-entire-graphs}.
For any local smooth parameterization $X(a,t)=(X^1,\cdots, X^n,X^{n+1})(a,t)$ of $\widehat{N}_t$, define
\[
 Q(a,t)=X^{n+1}(a,t)-v_s\bigl(X^1(a,t),\ldots,X^n(a,t),t\bigr).
\]
We use a local parameterization with normal velocity. Then
\begin{equation}\label{eq:comparison-exact}
\begin{aligned}
 &(\partial_t-\Delta_{\widehat{N}_t})Q
  +F\langle\nabla_{\widehat{N}_t}X^{n+1},\nabla_{\widehat{N}_t}Q\rangle\\
 &\qquad=\sum_{i,j=1}^n
   \left(\frac{(v_s)_i(v_s)_j}{1+|Dv_s|^2}-\nu_i\nu_j\right)(v_s)_{ij},
\end{aligned}
\end{equation}
where $\nu=(\nu_1,\ldots,\nu_{n+1})$ is a local unit normal.
All derivatives of $v_s$ are evaluated at
$(X^1(a,t),\ldots,X^n(a,t),t)$. In particular,
\begin{equation}\label{eq:comparison-first-order}
 |(\partial_t-\Delta_{\widehat{N}_t})Q|
 \le C_n\bigl(\|D^2v_s\|_{L^\infty}+\|F\|_{L^\infty}\bigr)
       |\nabla_{\widehat{N}_t}Q|.
\end{equation}
The supremum norms are over $\R^n\times[s,T]$.
\end{lemma}

\begin{proof}
In a local normal parameterization,
$\partial_tX=\Delta_{\widehat{N}_t}X+F\nu_{n+1}\nu$. By the chain rule,
\[
\begin{aligned}
 Q_t&=\partial_tX^{n+1}-(v_s)_t-\sum_i(v_s)_i\partial_tX^i,\\
 \Delta_{\widehat{N}_t}Q
 &=\Delta_{\widehat{N}_t}X^{n+1}-\sum_i(v_s)_i\Delta_{\widehat{N}_t}X^i\\
 &\quad-\sum_{i,j}(v_s)_{ij}(\delta_{ij}-\nu_i\nu_j),
\end{aligned}
\]
where
$\nabla_{\widehat{N}_t}X^i=e_i-\nu_i\nu$ and
$\langle\nabla_{\widehat{N}_t}X^i,\nabla_{\widehat{N}_t}X^j\rangle=\delta_{ij}-\nu_i\nu_j$.
Moreover,
\[
 \nabla_{\widehat{N}_t}Q=e_{n+1}-\sum_i(v_s)_ie_i
  -\left(\nu_{n+1}-\sum_i(v_s)_i\nu_i\right)\nu,
\]
hence
\[
\begin{aligned}
 \langle\nabla_{\widehat{N}_t}Q,\nabla_{\widehat{N}_t}X^{n+1}\rangle
 &=1-\nu_{n+1}\left(\nu_{n+1}-\sum_i(v_s)_i\nu_i\right),\\
 |\nabla_{\widehat{N}_t}Q|^2
 &=1+|Dv_s|^2-\left(\nu_{n+1}-\sum_i(v_s)_i\nu_i\right)^2.
\end{aligned}
\]
Substituting \eqref{eq:auxiliary-ivp} into the formulas for $Q_t$ and $\Delta_{\widehat{N}_t}Q$ produces \eqref{eq:comparison-exact}.
Choose $\varepsilon\in\{-1,1\}$ with
$\varepsilon\langle\nu,(-Dv_s,1)\rangle\ge0$. Then, we get
\[
\begin{aligned}
 \left|\nu-\varepsilon\frac{(-Dv_s,1)}{\sqrt{1+|Dv_s|^2}}\right|^2
 &\le\frac{2|\nabla_{\widehat{N}_t}Q|^2}{1+|Dv_s|^2},\\
 \left|\nu_i\nu_j-\frac{(v_s)_i(v_s)_j}{1+|Dv_s|^2}\right|
 &\le2\sqrt2\,|\nabla_{\widehat{N}_t}Q| \qquad(i,j\le n).
\end{aligned}
\]
Suppose $|z-f_0(y)|\le\omega(t)$ on $ \widehat{N}_t$.
Since $v_s(\cdot,s)=f_0$, we have $|Q|\le\omega(s)$ at time $s$.
We use \eqref{eq:comparison-first-order} and the maximum principle to show that this bound is preserved.
preserve this bound for $s\le t\le T$.
\eqref{eq:comparison-first-order}.
\end{proof}
Now we use maximum principle to show that our ancient flow stay close to our comparison graph.
\begin{lemma}[Comparison on a non-compact hypersurface]
\label{lem:constant-width}
Let $\{\widehat{N}_t\}_{t\le T}$ be a smooth family of nonempty hypersurfaces
without boundary, with proper spacetime track on each finite time interval,
moving with normal velocity
\[
 V^\perp=\mathbf H+\bigl(F(y,t)e_{n+1}\bigr)^\perp.
\]
Assume $F$ has compact horizontal support and bounded derivatives in
finite time intervals. Suppose that a smooth function
$f_0:\R^n\to\R$ has bounded positive-order derivatives and
\[
 |z-f_0(y)|\le\omega(s)\quad\text{for all }(y,z)\in N_s,
\]
where $\omega$ is bounded in every finite interval. For $s<T$, let
$v_s$ solve \eqref{eq:auxiliary-ivp}. Then
\begin{equation}\label{eq:comparison-width}
 \bigl|X^{n+1}(a,t)-v_s(X^1(a,t),\ldots,X^n(a,t),t)\bigr|
 \le\omega(s),\qquad s\le t\le T,
\end{equation}
for every local parameterization $X(a,t)\in \widehat{N}_t$.
\end{lemma}

\begin{proof}
For the comparison height $Q$ of Lemma~\ref{lem:comparison-height}, we have
\[
\begin{aligned}
 |(\partial_t-\Delta_{\widehat{N}_t})Q|&\le C_{s,T}|\nabla_{\widehat{N}_t}Q|,\\
 |Q|&\le\omega(t)+\|v_s(\cdot,t)-f_0\|_\infty\le C_{s,T}.
\end{aligned}
\]
Since $\sum_{i=1}^{n+1}|\nabla_{\widehat{N}_t}X^i|^2=n$ and
$(\partial_t-\Delta_{\widehat{N}_t})X=F\nu_{n+1}\nu$, we have
\[
\begin{aligned}
 (\partial_t-\Delta_{\widehat{N}_t})(1+|X|^2)
 &=-2n+2F\nu_{n+1}\langle X,\nu\rangle\\
 &\ge-(2n+\|F\|_{L^\infty})(1+|X|^2),\\
 |\nabla_{\widehat{N}_t}(1+|X|^2)|&\le2|X|\le1+|X|^2,
\end{aligned}
\]
with $\|F\|_{L^\infty}$ taken on $\R^n\times[s,T]$.
Choose $K>2n+\|F\|_{L^\infty}+C_{s,T}$, we obtain
\begin{equation}\label{eq:penalty-strict}
\begin{aligned}
 &(\partial_t-\Delta_{\widehat{N}_t})[e^{K(t-s)}(1+|X|^2)]\\
 &\qquad>C_{s,T}\bigl|\nabla_{\widehat{N}_t}[e^{K(t-s)}(1+|X|^2)]\bigr|.
\end{aligned}
\end{equation}
Since $Q-\omega(s)-\varepsilon e^{K(t-s)}(1+|X|^2)$ is
negative at $t=s$ and tends uniformly to $-\infty$ as $|X|\to\infty$,
the properness of the spacetime track of $\widehat{N}_t$ implies that any first zero occurs at a spatial interior point. At this point, we have
$\nabla_{\widehat{N}_t}Q=\varepsilon\nabla_{\widehat{N}_t}[e^{K(t-s)}(1+|X|^2)]$ and
\[
\begin{aligned}
 0&\le(\partial_t-\Delta_{\widehat{N}_t})
       [Q-\omega(s)-\varepsilon e^{K(t-s)}(1+|X|^2)]\\
 &\le C_{s,T}|\nabla_{\widehat{N}_t}Q|
       -\varepsilon(\partial_t-\Delta_{\widehat{N}_t})
          [e^{K(t-s)}(1+|X|^2)]<0,
\end{aligned}
\]
which contradicts \eqref{eq:penalty-strict}. We can repeat this argument to $- Q$ and
let $\varepsilon\downarrow0$ to get \eqref{eq:comparison-width}.
\end{proof}
Fix $t$ and $y$. By \eqref{eq:comparison-width}, for every $s<t$ the
heights of all points of $\widehat N_t$ above $y$ lie in an interval of length
$2\omega(s)$. If $\omega(s)\to0$ as $s\to-\infty$, this proves
injectivity of the horizontal projection without requiring convergence
of $v_s$.

\begin{proposition}[Ancient graphical rigidity]\label{prop:forced-rigidity}
Let $\{\widehat{N}_t\}_{t\leq T}$, $\omega,v_s$ be the the same as in Lemma \eqref{lem:constant-width}. We further assume that
\begin{equation}\label{eq:ancient-strip}
  \lim_{t\to-\infty}\omega(t)=0.
\end{equation}
Then $\widehat{N}_t$ is the graph of a unique continuous height function
$h(\cdot,t)$ on $\mathbb R^n$ for every $t\leq T$, and $h$ is jointly continuous in
$(y,t)$.
\end{proposition}

\begin{proof}
Fix $t\le T$. For any $s<t$, we have by Lemma~\ref{lem:constant-width},
\begin{equation}\label{eq:constant-width-comparison}
 |z-v_s(y,t)|\le\omega(s),\qquad (y,z)\in \widehat{N}_t.
\end{equation}

\emph{Injectivity.} If $(y,z_1),(y,z_2)\in \widehat{N}_t$, applying this estimate to both
points, we obtain
\[
 |z_1-z_2|\le |z_1-v_s(y,t)|+|z_2-v_s(y,t)|
 \le 2\omega(s).
\]
Since $s<t$ is arbitrary and $\omega(s)\to0$ as $s\to-\infty$,
$z_1=z_2$. Thus the horizontal projection
$\pi_t:\widehat{N}_t\to\R^n$, $(y,z)\mapsto y$ is injective.

\emph{Surjectivity.} For any compact set $K\subset\R^n$, let $H_K=\max_{y\in K}|f_0(y)|+\omega(t)$. 
Lemma~\ref{lem:constant-width} implies 
\begin{equation}\label{eq:zj bound}
 \pi_t^{-1}(K)\subset \widehat{N}_t\cap(K\times[-H_K,H_K]).
\end{equation}
The right-hand set is compact since the spacetime
track of $\widehat{N}_t$ is proper. Hence $\pi_t$ is proper. In particular,
$\pi_t(\widehat{N}_t)$ is a closed set of $\R^n$. Indeed,
let $y_j\in\pi_t(\widehat{N}_t)$ converge to $y$ and choose $(y_j,z_j)\in \widehat{N}_t$.
The set $K_0=\{y\}\cup\{y_j:j\ge1\}$ is compact. Thus $(y_j,z_j)$ has a
subsequence converging in $\pi_t^{-1}(K_0)$ to some $(y,z)\in \widehat{N}_t$,
so $y\in\pi_t(\widehat{N}_t)$.

Now, $\widehat{N}_t$ is an $n$-manifold without boundary,
and $\pi_t$ is continuous and injective. Invariance of domain in local charts imply $\pi_t$ is open. Thus, $\pi_t(\widehat{N}_t)$ is both open and closed. Since $\widehat{N}_t$ is nonempty and
$\R^n$ is connected, $\pi_t(\widehat{N}_t)=\R^n$, $\pi_t$ is a homeomorphism, and there is a unique
continuous $h(\cdot,t)$ such that
\[
 \widehat{N}_t=\{(y,h(y,t)):y\in\R^n\}.
\]

\emph{Joint continuity in $(y,t)$.}
Let $(y_j,t_j)\to(y,t)$ with $t_j,t\le T$, and $z_j=h(y_j,t_j)$. Choose a compact set $K\subset\R^n$
containing all sufficiently large $y_j$, and a finite interval
$[a,b]$ containing those $t_j$ and $t$.
By \eqref{eq:zj bound}, $|z_j|\leq H_K$. Since $\widehat{N}_t$ has proper spacetime track, 
$(y_j,z_j,t_j)$ have a convergent subsequence in $\{(X,\tau):\tau\le T,\ X\in \widehat N_\tau\}$, with limit $(y,z,t)$ and hence $(y,z)\in \widehat{N}_t$. Since $\pi_t$ is injective, $z=h(y,t)$. Moreover, every convergent
subsequence has this same limit. Since $(z_j)$ is bounded,
it follows that $z_j\to h(y,t)$. Thus, $h$ is jointly continuous.
\end{proof}

\subsection{A global normal graph}\label{sec:global-graph}
The comparison argument shows that $\widehat{N}_t$ is vertical graph over the asymptotic
planes of the ends of $\Sigma$. To express these as normal graphs over $\Sigma$,
we first show that $\Sigma$ has a uniform tubular neighborhood.

\begin{lemma}[A uniform normal neighborhood]\label{lem:tube}
Let $\Sigma$ be a complete, two-sided, properly embedded hypersurface
with a compact core and finitely many regular graphical ends satisfying
\textup{(SEP)}. There is $r_*>0$ such that
\begin{equation}\label{eq:uniform-normal-tube}
 \Psi:\Sigma\times(-r_*,r_*)\longrightarrow
 \{x\in\R^{n+1}:\dist(x,\Sigma)<r_*\}:=T_{r_*}(\Sigma),
 \qquad \Psi(p,r)=p+r\nu_\Sigma(p),
\end{equation}
is a diffeomorphism. Moreover,
\begin{equation}\label{eq:distance-in-tube}
 \dist\bigl(\Psi(p,r),\Sigma\bigr)=\abs{r}.
\end{equation}
\end{lemma}

\begin{proof}
Note that $\Sigma$ is smoothly embedded, and has compact core which has uniformly bounded second fundamental form. Moreover, $\Sigma$ has regular ends $\{E_j\}$ which is asymptotically Euclidean by \eqref{eq:end-two}, \eqref{eq:end-high}, we have uniform tubular neighborhoods for $\Sigma$. Thus $\Psi$ is a local diffeomorphism and is injective in each such neighborhood for a uniform normal radius. Suppose that there is no positive normal radius $r$ that can make $\Psi$ is globally injective on $\Sigma\times [-r,r]$, then there are distinct $(p_j,r_j),(q_j,s_j)$ with
\begin{equation}\label{eq:ass con}
 \Psi(p_j,r_j)=\Psi(q_j,s_j),\qquad
 |p_j-q_j|\le|r_j|+|s_j|\longrightarrow0.
\end{equation}
The base points $p_j,q_j$ can't stay bounded since $\Sigma$ has uniformly bounded curvature on compact sets and is embedded.
Thus both $p_j,q_j$ escape to infinity.
Condition \ref{eq:sep} implies that they eventually lie in the same end.
However, \eqref{eq:ass con} means that the horizontal distance of $(p_j,r_j), (q_j,s_j)$ tends to zero, so they lie in one uniform graphical neighborhood. This contradicts local injectivity. Thus, we can find $r_*>0$ so that 
$$ \Psi:\Sigma\times(-r_*,r_*)\longrightarrow
 T_{r_*}(\Sigma),
 \qquad \Psi(p,r)=p+r\nu_\Sigma(p)$$ is globally injective.

Fix such an $r_*$. Every
$x$ with $\dist(x,\Sigma)<r_*$ has a nearest-point normal representation
$x=\Psi(q,s)$ with $|s|=\dist(x,\Sigma)$ by properness of $\Sigma$. This proves surjectivity.
Combined with the injectivity and local smoothness of $\Psi$ proved above, \eqref{eq:uniform-normal-tube}
is a diffeomorphism.
\end{proof}

Then, we use Proposition \ref{prop:forced-rigidity} and Lemma \ref{lem:tube} to prove the entire graphicality of the ancient flow given in Theorem \ref{thm:main}.
\begin{proposition}[Global graphicality]\label{prop:global-graph}
Assume $\Sigma$, $\{M_t\}_{t\leq 0}$ are given in Theorem \ref{thm:main}. Then
\begin{equation}\label{eq:thinness-assumption}
 \sup_{x\in M_t}\dist(x,\Sigma)\longrightarrow0
 \qquad\text{as }t\to-\infty.
\end{equation}
There is $T<0$ such that the entire hypersurface $M_t$ is a normal graph
over $\Sigma$ for every $t\le T$. Its graph function $u$ satisfies
\begin{equation}\label{eq:global-Ck-convergence}
 \lim_{t\to-\infty}\norm{u(\cdot,t)}_{C^k(\Sigma)}=0
 \qquad\text{for every fixed integer }k\ge0.
\end{equation}
\end{proposition}

\begin{proof}
Note that Lemma~\ref{lem:thinness} implies
\begin{equation}\label{eq:delta-envelope}
 \sup_{M_t}\dist(x,\Sigma)\le\delta(t)\longrightarrow0
 \qquad(t\to-\infty).
\end{equation}
This proves \eqref{eq:thinness-assumption}.

Next, we prove the graphicality of $M_t$ on each fixed end $\Sigma_j=\{(y,f(y)):y\in \Pi,\, |y|\ge R_0\}$. Without loss of generality, $\Pi=\mathbb R^{n}\times\{0\}$.

Let $d_*>0$ be the constant in \eqref{eq:sep}, choose $0<a<\min\{1,d_*/4\}$ and $R>R_0+3$ so large
that the closed strip
\[
 \{|y|\ge R-2,\ |z-f(y)|\le a\}
\]
has distance greater than $a$ from the compact core. By \textup{(SEP)},
its distance from every other end is at least $d_*-a$.
For $\delta(t)<a$, each $(y,z)\in M_t$ in this strip has a nearest
point $(y',f(y'))$ on $\Sigma_j$. Since $|y-y'|\le\delta(t)<1$,
the segment $[y,y']$ lies in $\{|y|>R_0\}$. Hence, for all sufficiently
negative $t$,
\[
 |z-f(y)|\le |z-f(y')|+\|Df\|_\infty|y-y'|
 \le (1+\|Df\|_\infty)\delta(t)<a/2.
\]
In particular, $M_t$ does not meet the sides $|z-f(y)|=a$ of the strip.
By local smooth convergence with multiplicity one, there is a smooth
function $h$ on the fixed annulus $R-2<|y|<R+2$ for $t\le T_R$ such that
\[
 M_t\cap\{R-2<|y|<R+2,\ |z-f(y)|<a\}
 =\{(y,h(y,t)):R-2<|y|<R+2\}.
\]
Now, we extend $f$ smoothly to $f_0$ on $\Pi$, equal to $f$ on $|y|\ge R-2$.
Choose $\chi=0$ on $|y|\le R-\frac32$ and $\chi=1$ on
$|y|\ge R-\frac12$, and let
\[
 g(y,t)=\begin{cases}
 f_0(y),&|y|\le R-\frac32,\\
 f_0(y)+\chi(y)(h(y,t)-f(y)),&R-\frac32<|y|\le R.
 \end{cases}
\]
By construction, the capped hypersurface $\widehat N_t:=N_t\cup\{(y,g(y,t)):|y|\le R\}$ is smooth,
without boundary, and satisfies
\begin{equation}\label{eq:capped-strip}
 |z-f_0(y)|\le C\delta(t),\qquad(y,z)\in\widehat N_t.
\end{equation}
The track of $N_t$ is closed in the track of $M_t$ because
$M_t$ misses the sides of the strip. On each compact time interval,
the added graph has compact track. Thus the spacetime track of
$\widehat N_t$ is proper on every such interval. 

Let $F=g_t-\mathcal A^{ij}(Dg)g_{ij}$ on $|y|<R$ and $F=0$ outside.
Since $g=h$ near $|y|=R$, $F$ is smooth and $F(\cdot,t)$ is compactly supported, and the derivatives of $F$ are bounded on every compact time interval.
The normal velocity of $\hat N(t)$ is
$\mathbf H_{\widehat N_t}+(F(y,t)e_{n+1})^\perp$. By
Proposition~\ref{prop:forced-rigidity}, we can extend $h$ continuously with
\begin{equation}\label{eq:exterior-continuous-graph}
 N_t=\{(y,h(y,t)):|y|\ge R\},\qquad
 |h(y,t)-f(y)|\le C\delta(t).
\end{equation}

\emph{Smoothness.}
Orient $N_t$ outward from $\{z<h(y,t)\}$. Then $\nu_{n+1}$ satisfies $ \nu_{n+1}\ge0$, and
\[
 (\partial_t^\perp-\Delta_{N_t})\nu_{n+1}
 =|A_{N_t}|^2\nu_{n+1}.
\]
If $\nu_{n+1}=0$ at some point, strong maximum principle implies that $\nu_{n+1}=0$ on an earlier open patch. Integrating along the tangent vector field $e_{n+1}$, we get a vertical segment, which contradicts to the fact that $\pi_t$ is injective.
Thus $\nu_{n+1}>0$. The horizontal projection is a local
diffeomorphism, so $h$ is smooth in space and time.

To prove the higher derivative estimates, fix $B_{\sqrt{2n+1}}(y_0)\subset \mathbb R^n\setminus B_R^n$. For $\tau\le T_R$, we have 
$$|h(y,\tau)|\le|f(y_0)|+|y-y_0|\|Df\|_\infty+C\delta(\tau)$$ 
and
\begin{equation}\label{eq:cm-local-height}
 \sup_{B_{\sqrt{2n+1}}(y_0)}|h(y,\tau)-f(y_0)|
 \le\sqrt{2n+1}\,\|Df\|_\infty+C\delta(\tau).
\end{equation}
by \eqref{eq:exterior-continuous-graph}. Since $\delta(t)$ is non-decreasing, we can apply \cite[Theorem~1]{CM04} to $h-f(y_0)$ on
$B_{\sqrt{2n+1}}(y_0)\times[t-1/(4n),t+1-1/(4n)]$ for
$t\le T_R-1$ to get a constant $C>0$ independent of $y_0,t$ so that
$$|Dh(y_0,t)|\le C.$$
The estimate holds at every center with
$|y_0|>R+\sqrt{2n+1}$. On a smaller exterior region, the
Ecker--Huisken estimates \cite[Theorems~3.1 and~3.4]{EH91}
therefore bound all spatial derivatives on fixed interior cylinders.
Since $f$ is stationary,
\begin{equation}\label{eq:exterior-difference-equation}
 \partial_t(h-f)-\mathcal A^{ij}(Dh)(h-f)_{ij}
 =\bigl(\mathcal A^{ij}(Dh)-\mathcal A^{ij}(Df)\bigr)f_{ij}.
\end{equation}
The right-hand side equals $b^k(h-f)_k$, where
\[
 b^k=f_{ij}\int_0^1\partial_{p_k}\mathcal A^{ij}
                  \bigl(Df+\theta(Dh-Df)\bigr)\,d\theta .
\]
The gradient bound ensures uniform parabolicity. The higher derivative
estimates for $h$ and $f$ bound all derivatives of the coefficients.
Interior estimates for linear parabolic
equations and \eqref{eq:exterior-continuous-graph} imply
\[
 \|h(\cdot,t)-f\|_{C^k}\le C_k\delta(t)\longrightarrow0
\]
outside a larger collar. Since $f$ has the expansion \eqref{eq:end-two}, \eqref{eq:end-high}, this together with \eqref{eq:local con} imply that $M_t=\Graph_{u(t)}$ for $t\leq T$ for some smooth fucntions $u:\Sigma\times (-\infty,T]\to \mathbb R$ with $\|u(\cdot,t)\|_{C^k(\Sigma)}\to 0$ as $t\to-\infty$. The convergence is multiplicity one since the convergence in a compact is multiplicity one.

\end{proof}

\section{Exponential decay}\label{sec:exp dec}
\subsection{Integrability and \texorpdfstring{$L^2$}{L2} estimates}\label{sec:integrability}

Throughout this section, $\norm{\cdot}_p$ denotes the norm in
$L^p(\Sigma,d\mu_\Sigma)$, and
$\ip fg=\int_\Sigma fg\dd\mu_\Sigma$.

Let $B^\Sigma_r(x)$ denote an intrinsic ball of radius $r>0$ in $\Sigma$ with center $x\in\Sigma$. Suppose $w$ solves a homogeneous scalar uniformly parabolic equation on $\Sigma$ with uniformly smooth bounded coefficients in the atlas. We choose fixed $r_0,\tau_0>0$ such that
\begin{align}
 |\nabla^j w(x,t)|
 &\le C_j\int_{t-\tau_0}^{t}
       \int_{B^\Sigma_{r_0}(x)}|w(y,s)|\dd\mu_\Sigma(y)\dd s,
       \label{eq:local-L1-estimate}\\
 |\nabla^j w(x,t)|^2
 &\le C_j\int_{t-\tau_0}^{t}
       \int_{B^\Sigma_{r_0}(x)}|w(y,s)|^2\dd\mu_\Sigma(y)\dd s.
       \label{eq:local-L2-estimate}
\end{align}
These bounds follow from the local mean-value inequality and interior
derivative estimates on fixed parabolic cylinders; see \cite{Lieberman96}.
The constants are independent of the center since $\Sigma$ is asymptotically Euclidean. 

By Proposition~\ref{prop:global-graph}, the flow $M_t$ is an entire normal graph over $\Sigma$ for $t\le T$ for some sufficiently negative $T$. The profile function $u$ has uniformly small bounded derivatives. Thus, equation \eqref{eq:quasilinear} is uniformly parabolic. We can apply \eqref{eq:local-L1-estimate}, \eqref{eq:local-L2-estimate} and the standard estimates for quasi-linear parabolic equations to the solution of it. 

\begin{proposition}[Integrability and convergence of the graph norms]\label{prop:integrable-graph-norms}
Under the hypotheses of Theorem~\ref{thm:main}, the global graph function $u$ satisfies
\begin{equation}\label{eq:integrable-C4}
 \sigma(t):=\norm{u(t)}_{C^4(\Sigma)}\in L^1(( -\infty,T]),
 \qquad \sigma(t)\longrightarrow0,
\end{equation}
and
\begin{equation}\label{eq:L2-past-zero}
 u(t)\in L^1(\Sigma)\cap L^2(\Sigma),\qquad
 \norm{u(t)}_{L^1}+\norm{u(t)}_{L^2}\longrightarrow0
 \quad(t\to-\infty).
\end{equation}
Also, $u\in L^2_{\mathrm{loc}}(( -\infty,T];H^2(\Sigma))$ and $u_t\in L^2_{\mathrm{loc}}(( -\infty,T];L^2(\Sigma))$. Its $L^2$ representative is continuous in time and satisfies the energy identities used below.
\end{proposition}

\begin{proof}
By Lemma~\ref{lem:tube} and the uniform bounds for the graph Jacobian,
the following inequalities hold in $[0,\infty]$:
\begin{equation}\label{eq:distance-L1-equivalence}
 C^{-1}\norm{u(t)}_1\le D(t)\le C\norm{u(t)}_1.
\end{equation}
Thus $\norm{u(t)}_1\in L^1((-\infty,T])$.
The mean-value formula in \eqref{eq:quasilinear} shows that $u$ solves
a homogeneous linear uniformly parabolic equation. By
\eqref{eq:local-L1-estimate}, we get
\begin{equation}\label{eq:C4-moving-integral}
 \sigma(t)\le C\int_{t-\tau_0}^{t}\norm{u(s)}_1\dd s
              \le C\int_{t-\tau_0}^{t}D(s)\dd s\longrightarrow0.
\end{equation}
By Tonelli's theorem,
$\int_{-\infty}^T\sigma(t)\dd t
\le C\tau_0\int_{-\infty}^T D(s)\dd s<\infty$.
We integrate \eqref{eq:local-L1-estimate} over the center and use
$\sup_y\mu_\Sigma(B^\Sigma_{r_0}(y))<\infty$ to obtain
\begin{equation}\label{eq:L1-every-time}
 \norm{u(t)}_1
 \le C\int_{t-\tau_0}^{t}\norm{u(s)}_1\dd s
 \le C\int_{-\infty}^{t}D(s)\dd s\longrightarrow0.
\end{equation}
Since $\|u(\cdot,t)\|_{C^0(\Sigma)}\to 0$ as $t\to-\infty$, we can decrease $T$ if necessary so that $|u(x,t)|\le1$ on $\Sigma\times (-\infty,T]$. Then
\begin{equation}\label{eq:L1-to-L2}
 \norm{u(t)}_2^2\le\norm{u(t)}_1\longrightarrow0,
 \qquad
 \int_{-\infty}^T\norm{u(t)}_2^2\dd t<\infty.
\end{equation}
Similarly, by \eqref{eq:local-L2-estimate},
\begin{equation}\label{eq:global-L2-derivatives}
 \norm{\nabla^j u(t)}_2^2
 \le C_j\int_{t-\tau_0}^{t}\norm{u(s)}_2^2\dd s.
\end{equation}
By this estimate and $\norm{u_t}_2\le C\norm u_{H^2}$,
$u\in L^2_{\mathrm{loc}}H^2\cap H^1_{\mathrm{loc}}L^2$.
The continuous $L^2$ representative and the projected energy identities
follow from absolute continuity.
\end{proof}
\subsection{Positive mode dominance and exponential decay}\label{sec:positive-modes}
In this subsection, we use spectral analysis show that the profile function get in Section \ref{sec:graph} has positive dominant modes and exponential decay. Recall $P_+f=\sum_{i=1}^I\langle f,\phi_i\rangle \phi_i$ for $f\in L^2(\Sigma)$. Let $P_-=1-P_+$. We first derive an inequality for the error difference of two ancient graphical flows. 
\begin{lemma}[Nonlinear remainder estimates]\label{lem:nonlinear-remainder-estimates}
Suppose $u,v$ are smooth graph functions satisfying \eqref{eq:quasilinear} with $\|u(\cdot,t)\|_{C^3(\Sigma)}$, $\|v(\cdot,t)\|_{C^3(\Sigma)}$ sufficiently small,
and $u(\cdot,t)-v(\cdot,t)\in H^2(\Sigma)$. We define
\[
 w=u-v,\qquad G=\cN(u)-\cN(v),\qquad
 \varepsilon(t)=\norm {u(\cdot,t)}_{C^3(\Sigma)}+\norm {v(\cdot,t)}_{C^3(\Sigma)}.
\]
Then
\begin{equation}\label{eq:nonlinear-difference}
 \norm G_2\le C\varepsilon\norm w_{H^2},\qquad
 \norm{P_+G}_2\le C\varepsilon\norm w_2,
\end{equation}
and, for every $\phi\in E_+$,
\begin{equation}\label{eq:remainder-energy}
 |\ip{w-\phi}{G}|
 \le C\varepsilon\bigl(\norm{w-\phi}_{H^1}^2
              +\norm\phi_2\norm{w-\phi}_2\bigr).
\end{equation}
\end{lemma}

\begin{proof}
Denote $f_\theta=v+\theta w$, $0\le\theta\le1$, and write $\cN$ as $\cN =\cN(m,p_i,r_{ij})$, where $(m,p,r)=(f,\nabla f,\nabla^2f)$ for a graph function $f$. For $\eta\in C_c^\infty(\Sigma)$, we have
\begin{align*}
D\cN(f_\theta)[\eta]=\left.\frac d{ds}\right|_{s=0}\cN(f_\theta+s\eta)=\frac{\partial\cN}{\partial r_{ ij}}(f_\theta )\nabla_i\nabla_j\eta
 +\frac{\partial\cN}{\partial p_{i}}(f_\theta)\nabla_i\eta
 +\frac{\partial\cN}{\partial m}(f_\theta )\eta 
\end{align*}
The fundamental theorem of calculus implies
\begin{equation}\label{eq:reminder diff}
G=\int_0^1D\cN(f_\theta)[w]\dd\theta
\end{equation}
By definition of $\varepsilon$,
\begin{equation}\label{eq:f}
    \|f_\theta\|_{C^3(\Sigma)}\le\varepsilon.
\end{equation}
The coefficient $\partial\cN/\partial r_{ij}$ depends only on
$x,f_\theta,\nabla f_\theta$. Its first two spatial derivatives therefore
involve at most three derivatives of $f_\theta$. Since $D\cN(0)=0$,
\cite[Section~2.2 and Lemma~4.1]{CHL25} and \eqref{eq:f} imply
\[
 \left\|\frac{\partial\cN}{\partial r_{ ij}}(f_\theta )\right\|_{C^2(\Sigma)}
 +\left\|\frac{\partial\cN}{\partial p_{i}}(f_\theta)\right\|_{C^1(\Sigma)}
 +\left\|\frac{\partial\cN}{\partial m}(f_\theta )\right\|_{C^0(\Sigma)}
 \le C\varepsilon.
\]
Thus $\norm{D\cN(f_\theta)[\eta]}_2\le C\varepsilon\norm\eta_{H^2}$,
which proves the first estimate in \eqref{eq:nonlinear-difference}.
For $\phi\in E_+$ and $\eta\in C_c^\infty(\Sigma)$, we integrate by parts twice:
\[
 \begin{aligned}
 \ip\phi{D\cN(f_\theta)[\eta]}
 =\int_\Sigma \eta\Bigg[&
 \nabla_j\nabla_i\!\left(\phi\frac{\partial\cN}{\partial r_{ij}}(f_\theta)\right)
 -\nabla_i\!\left(\phi\frac{\partial\cN}{\partial p_i}(f_\theta)\right)\\
 &+\phi\frac{\partial\cN}{\partial m}(f_\theta)\Bigg]\dd\mu_\Sigma.
 \end{aligned}
\]
Fix $f_\theta$, we can  approximate $w$ in $H^2(\Sigma)$ by compactly supported smooth functions in $H^2(\Sigma)$ (since $\Sigma$ is complete and asymptotically Euclidean, this approximation is valid). This extends the inequality to
$w\in H^2$. Since the eigen-values of $L$ on $E_+$ is bounded, and $\|A\|_{C^0(\Sigma)}<C$, $\norm\phi_{H^2}\le C\norm\phi_2$ for $\phi\in E_+$ by elliptic regularity. This implies
\[
 |\ip\phi{D\cN(f_\theta)[w]}|
 \le C\varepsilon\norm w_2\norm\phi_{H^2}
 \le C\varepsilon\norm w_2\norm\phi_2.
\]
Integration in $\theta$ and and take supremum for $\{\phi\in E_+|\|\phi\|=1\}$ prove the second estimate in
\eqref{eq:nonlinear-difference}.

For compactly supported smooth $\eta$,
\[
 \begin{aligned}
 \int_\Sigma\eta\frac{\partial\cN}{\partial r_{ij}}(f_\theta)
                   \nabla_i\nabla_j\eta\dd\mu_\Sigma
 &=-\int_\Sigma\frac{\partial\cN}{\partial r_{ij}}(f_\theta)
                   \nabla_i\eta\nabla_j\eta\dd\mu_\Sigma\\
 &\quad-\int_\Sigma\eta
       \nabla_i\!\left(\frac{\partial\cN}{\partial r_{ij}}(f_\theta)\right)
                   \nabla_j\eta\dd\mu_\Sigma.
 \end{aligned}
\]
We include the first-order and zeroth-order terms and obtain
$|\ip\eta{D\cN(f_\theta)[\eta]}|\le C\varepsilon\norm\eta_{H^1}^2$.
For $\eta\in H^2(\Sigma)$, we insert $\chi_R^2$, where $0\le\chi_R\le1$,
$\chi_R=1$ on $B_R$, $\supp\chi_R\subset B_{2R}$ and
$|\nabla\chi_R|\le C/R$. The extra term satisfies
\[
 \left|-2\int_\Sigma\chi_R\eta
       \frac{\partial\cN}{\partial r_{ij}}(f_\theta)
       (\nabla_i\chi_R)(\nabla_j\eta)\dd\mu_\Sigma\right|
 \le \frac{C\varepsilon}{R}\norm\eta_2\norm{\nabla\eta}_2\to0.
\]
The same energy estimate holds on $H^2$ by dominated convergence.
Also,
$\norm{D\cN(f_\theta)[\phi]}_2\le C\varepsilon\norm\phi_{H^2}
\le C\varepsilon\norm\phi_2$.
Let $\eta=w-\phi$. By linearity,
\[
 \begin{aligned}
 |\ip{w-\phi}G|
 &\le\int_0^1\left(
       |\ip\eta{D\cN(f_\theta)[\eta]}|
       +\norm\eta_2\norm{D\cN(f_\theta)[\phi]}_2\right)\dd\theta\\
 &\le C\varepsilon\bigl(\norm{w-\phi}_{H^1}^2
                +\norm\phi_2\norm{w-\phi}_2\bigr).
 \end{aligned}
\]
\end{proof}

Then we use the spectral decomposition to get the spectral differential inequalities for different modes. This will imply the exponential decay together with the condition \eqref{eq:intro-integral}.  
\begin{lemma}[Spectral differential inequalities]\label{lem:spectral-ode}
Suppose that 
\[
 w\in H^1_{\rm loc}((-\infty,T];L^2(\Sigma))
 \cap L^2_{\rm loc}((-\infty,T];H^2(\Sigma))
\]
and satisfies
\begin{equation}\label{eq:linear-difference-merged}
 w_t=Lw+G,
\end{equation}
where the energy identities are valid and $G$ satisfies
\eqref{eq:nonlinear-difference}--\eqref{eq:remainder-energy}
of Lemma~\ref{lem:nonlinear-remainder-estimates}, with size
$\varepsilon(t)$.
If $\varepsilon$ is sufficiently small and $I>0$, then
$p=\norm{P_+w}_2$ and $q=\norm{P_-w}_2$ satisfy
\begin{equation}\label{eq:ode-pq-merged}
 \begin{aligned}
- \lambda_Ip-C\varepsilon(p+q)&\le p'
       \le-\lambda_1p+C\varepsilon(p+q),\\
 q'&\le C\varepsilon(p+q).
 \end{aligned}
\end{equation}
The inequalities hold almost everywhere. If $\varepsilon$ is sufficiently small and $E_+=\{0\}$, then
$(\norm w_2)'\le C\varepsilon\norm w_2$.
\end{lemma}

\begin{proof}
Suppose first that $I>0$. Since the projections commute with $L$, we have  
\[
 \tfrac12(p^2)'=\ip{P_+w}{LP_+w}+\ip{P_+w}{P_+G},
 \qquad
 |\ip{P_+w}{P_+G}|\le C\varepsilon p(p+q).
\]
by \eqref{eq:nonlinear-difference}. By definition of $E_+$ and $P_+$, we have 
$$-\lambda_Ip^2\le\ip{P_+w}{LP_+w}\le-\lambda_1p^2.$$ 
We divide by $p$ whenever $p>0$ to obtain the bounds for $p'$.

To prove the inequality for $q'$, let $\phi=P_+w$ in \eqref{eq:remainder-energy} to obtain
\begin{equation}\label{eq:neg err}
 |\ip{P_-w}G|
\le C\varepsilon\bigl(\norm{\nabla P_-w}_2^2+q^2+pq\bigr)
\end{equation}
Since $P_-w=w-P_+w\in E_+^\perp\cap H^2(\Sigma)$, Theorem\ref{thm:pre} (1) implies 
$$Q(P_-w,P_-w)\geq 0$$
Note, $A_\Sigma$ is uniformly bounded since $\Sigma$ has regular end of form \ref{eq:end-two}, \ref{eq:end-high}. Using \eqref{eq:neg err}, and taking $\varepsilon>0$ small so that $1-C\varepsilon>0$, we get
\begin{align*}
 \tfrac12(q^2)'=&\ip{P_-w}{LP_-w}+\ip{P_-w}{G}\\
       \leq &-\|\nabla P_-w\|_2^2+\int_{\Sigma}|A_\Sigma|^2(P_-w)^2\dd\mu_\Sigma+C\varepsilon\bigl(\norm{\nabla P_-w}_2^2+q^2+pq\bigr)\\
       \leq &-(1-C\varepsilon)Q(P_-w,P_-w) +C\varepsilon \|A_\Sigma\|_{\infty}^2 \int_{\Sigma}(P_-w)^2\dd\mu_\Sigma+C\varepsilon q(p+q)\\
       \leq& C' \varepsilon q^2+C\varepsilon q(p+q)\\
 \le& C''\varepsilon q(p+q).
\end{align*}
Division by $q>0$ to yields the inequality for $q'$. The functions $p$ and $q$ are locally absolutely continuous. Their derivatives vanish almost everywhere on their respective zero sets.

If $E_+=\{0\}$,stability implies that $Q(w,w)\geq 0$ and the same arguments with $\phi=0$ proves the assertion.
\end{proof}
No we derive the positive-mode dominance exponential decay of the profile function of the flow got in Section \ref{sec:graph} by using the arguments in \cite{MZ,CM22}. 
\begin{proposition}[Positive mode dominance and exponential decay]\label{prop:positive-dominance}
Suppose the hypotheses of Lemma~\ref{lem:spectral-ode} hold with $\sup_{t\le T}\varepsilon(t)$ sufficiently small. Assume  
\begin{equation}\label{eq:integrable-perturbation-merged}
 \varepsilon(t)\longrightarrow0,\qquad
 \int_{-\infty}^T\varepsilon(t)\dd t<\infty,\qquad
 \norm{w(t)}_2\longrightarrow0
 \quad(t\to-\infty).
\end{equation}
If $E_+=\{0\}$, then $w=0$. Otherwise, after decreasing $T$,
\begin{equation}\label{eq:positive-dominance-merged}
 q(t)\le p(t),\qquad q(t)=o(p(t))
 \quad(t\to-\infty)
\end{equation}
for every nonzero solution, and
\begin{equation}\label{eq:initial-exponential-merged}
 \norm{w(t)}_2\le\sqrt2\,p(T)
  \exp\!\left(-\lambda_I(t-T)+2C\int_t^T\varepsilon(s)\dd s\right),\quad t\leq T.
\end{equation}
\end{proposition}

\begin{proof}
We adapt the argument of Choi and Mantoulidis~\cite[Claims~4.4 and 4.5]{CM22}.
Suppose $I>0$ and fix $\eta>0$. Since $\lambda_I<0$, and $\varepsilon(t)\to 0$, by the lower bound for $p'$ in \eqref{eq:ode-pq-merged}, 
\[
 (q-\eta p)'\le C\varepsilon(1+\eta)(p+q)+\eta\lambda_I p \leq C(1+\eta)\varepsilon(q-\eta p).
\]
for $t\leq T$ if we take $T=T(\eta)$ sufficiently negative so that $\varepsilon(t)$ is sufficiently small. Thus, for $s<t\le T$, we have
\[
 q(t)-\eta p(t)
 \le e^{C(1+\eta)\int_s^t\varepsilon(\tau)d\tau}
       \bigl(q(s)-\eta p(s)\bigr)\longrightarrow0
 \quad(s\to-\infty).
\]
The exponential factor is bounded because $\varepsilon(t)\in L^1(\mathbb R_-)$.
This implies
\begin{equation}\label{eq:q eta p}
    q(t)\le\eta p(t),\quad t\leq T(\eta).
\end{equation}
We take $\eta=1$ to obtain $q\le p$ for $t\leq T=T(1)$. Substituting this into the inequality for $p'$ in \eqref{eq:ode-pq-merged}, we get
\begin{equation}\label{eq:ode p}
 (-\lambda_I-2C\varepsilon)p\le p'\le(-\lambda_1+2C\varepsilon)p.
\end{equation}
Thus $p>0$ or $p\equiv0$. In the latter case $q\le p$ implies
$w=0$ on $(-\infty,T]$. By \eqref{eq:ode-pq-merged}, $(p+q)'\le C(p+q)$,
so $w$ remains zero on the original time interval.
Since $\eta>0$ in \eqref{eq:q eta p} is arbitrary, $q=o(p)$
as $t\to-\infty$ for every nonzero solution.
Integrating  the lower bound in \eqref{eq:ode p}
over $[t,T]$ and using $\norm w_2\le\sqrt2p$ for $t\le T(1)$, we
obtain \eqref{eq:initial-exponential-merged}.

If $E_+=\{0\}$, Lemma~\ref{lem:spectral-ode} and
\eqref{eq:integrable-perturbation-merged} imply
\[
 \norm{w(t)}_2\le\norm{w(s)}_2
 \exp\!\left(C\int_s^t\varepsilon(\tau)\dd\tau\right)
 \longrightarrow0\qquad(s\to-\infty).
\]
Thus $w=0$.
\end{proof}



\begin{corollary}[Exponential convergence of the entire graph]
\label{cor:merged-exponential}
Under the hypotheses of Theorem~\ref{thm:main}, the entire normal
graph obtained in Proposition~\ref{prop:global-graph}
is stationary if $\operatorname{ind}(\Sigma)=0$. Otherwise, for every
fixed $k$,
\begin{equation}\label{eq:merged-time-decay}
 \norm{u(t)}_2+\norm{u(t)}_{C^k(\Sigma)}
 \le C_k e^{-\lambda_I(t-T)}\qquad(t\le T),
\end{equation}
and if $u\not\equiv0$ on $(-\infty,T]$, then
\[
 \norm{P_-u(t)}_2=o\bigl(\norm{P_+u(t)}_2\bigr).
\]
\end{corollary}

\begin{proof}
We apply Lemma~\ref{lem:nonlinear-remainder-estimates} with $w=u$, $v=0$
and $\varepsilon(t)=\norm{u(\cdot,t)}_{C^3(\Sigma)}$.
By Proposition~\ref{prop:integrable-graph-norms}, $\varepsilon(t)\le\sigma(t)$
and $\norm{w(t)}_2\to0$, so \eqref{eq:integrable-perturbation-merged} holds.
The $L^2$ assertions follow from Proposition~\ref{prop:positive-dominance}.
By \eqref{eq:local-L2-estimate},
\[
 \norm{u(t)}_{C^k}
 \le C_k\left(\int_{t-\tau_0}^t\norm{u(s)}_2^2\dd s\right)^{1/2}
 \le C'_k e^{-\lambda_I(t-T)}.
\]
\end{proof}

\begin{remark}
We will use the following estimate in the proofs of
Lemma~\ref{lem:chl-parameter-estimates} and
Theorem~\ref{thm:chl-classification-merged}. Assume $I>0$ and let
\[
 \lambda'_{J+1}=0,\qquad
 P_{<i}=\sum_{k<i}P_k,\qquad P_{\le i}=P_{<i}+P_i
 \qquad(1\le i\le J).
\]
Let $u,v$ be smooth solutions of \eqref{eq:quasilinear} on
$\Sigma\times(-\infty,0]$. Suppose that for some $\delta>0$ and
every fixed $k\ge0$,
\[
 \|u(t)\|_2+\|v(t)\|_2+\|u(t)\|_{C^k}+\|v(t)\|_{C^k}
 \le C_k e^{\delta t}\qquad(t\le0).
\]
Let $w=u-v,\qquad G=\cN(u)-\cN(v),\qquad
 \varepsilon(t)=\|u(t)\|_{C^3}+\|v(t)\|_{C^3}.$
Fix $1\le i\le J$ and suppose that
\[
 \sup_{t\le0}\varepsilon(t)\le\varepsilon_*,\qquad
 \int_{-\infty}^0\varepsilon(t)\dd t\le1,\qquad
 \lim_{t\to-\infty}e^{\lambda'_{i+1}t}\|w(t)\|_2=0.
\]
Then, for $\varepsilon_*$ sufficiently small,
\begin{equation}\label{eq:chl-partial-estimates}
 \|w(t)\|_2\le Ce^{-\lambda'_it}\|P_{\le i}w(0)\|_2
 \qquad(t\le0).
\end{equation}
Here $C$ is independent of $u,v$ and $i$.
For $i=J$, $lim_{t\to-\infty}\|w\|_2=0$ follows from the decay of $u$ and $v$.
Since $P_{\le J}=P_+$, equality of $P_+u(0)$ and $P_+v(0)$ then
implies $u=v$ on $\Sigma\times(-\infty,0]$.

\begin{proof}
Same as above proof, we have
\[
 \|w(t)\|_{H^2}^2\le C\int_{t-\tau_0}^t\|w(s)\|_2^2\dd s.
\]
By \eqref{eq:nonlinear-difference},
$w_t=Lw+G\in L^2_{\mathrm{loc}}((-\infty,0];L^2(\Sigma))$.
Thus $w$ has the regularity required in Lemma~\ref{lem:spectral-ode}.
Denote $p=\|P_{\le i}w\|_2$ and $q=\|(1-P_{\le i})w\|_2$.
As in Lemma~\ref{lem:spectral-ode},
\[
 p'\ge-\lambda'_i p-C\varepsilon(p+q),\qquad
 q'\le-\lambda'_{i+1}q+C\varepsilon(p+q).
\]
Indeed, for $z=(1-P_{\le i})w$, we have
$\langle z,Lz\rangle\le-\lambda'_{i+1}q^2$, and
\eqref{eq:remainder-energy} with $\phi=P_{\le i}w$ implies
\[
 \tfrac12(q^2)'\le (1-C\varepsilon)\langle z,Lz\rangle
                      +C\varepsilon q(p+q).
\]
Choose $\varepsilon_*$ so small that
$4C\varepsilon_*<\min_{1\le i\le J}(\lambda'_{i+1}-\lambda'_i)$.
Then
\[
 (q-p)'\le(-\lambda'_{i+1}+2C\varepsilon)(q-p)
  +(\lambda'_i-\lambda'_{i+1}+4C\varepsilon)p
 \le(-\lambda'_{i+1}+2C\varepsilon)(q-p).
\]
For $s<t\le0$,
\[
 e^{\lambda'_{i+1}t}(q-p)(t)
 \le e^{2C\int_s^t\varepsilon(\tau)\dd\tau}
       e^{\lambda'_{i+1}s}(q-p)(s)\longrightarrow0
 \quad(s\to-\infty).
\]
Thus $q\le p$. We integrate $p'\ge(-\lambda'_i-2C\varepsilon)p$
from $t$ to $0$ and use $\|w(t)\|_2\le\sqrt2\,p(t)$ to obtain
\eqref{eq:chl-partial-estimates}.
\end{proof}
\end{remark}

\section{Classification of ancient solutions}\label{sec:completion}

\subsection{Classification}\label{subsec:id}

Assume $I>0$. We first show that every sufficiently small
$h\in E_+$ is the projection $P_+V_{\mathbf a}(0)$ of a unique
CHL solution with small parameter $\mathbf a$.

\begin{lemma}[Terminal projection of the CHL family]\label{lem:chl-parameter-estimates}
For all sufficiently small $0<r<\rho$ and all
$|\mathbf a|,|\mathbf b|\le r$, we have
\begin{equation}\label{eq:chl-original-parameters}
\begin{aligned}
 \|V_{\mathbf a}(0)-V_{\mathbf b}(0)\|_2
 &\le C|\mathbf a-\mathbf b|,\\
 \|P_+(V_{\mathbf a}(0)-V_{\mathbf b}(0))-f_{\mathbf a-\mathbf b}\|_2
 &\le Cr|\mathbf a-\mathbf b|,
\end{aligned}
\end{equation}
where $C$ is independent of $r$, $\mathbf a$ and $\mathbf b$.
For every $h\in E_+$ with $\|h\|_2\le r/2$, there is a unique
$\mathbf a\in\overline B^I_r(0)$ such that
$P_+V_{\mathbf a}(0)=h$.
\end{lemma}

\begin{proof}
Recall the partial sums $V_{\mathbf a}^{(i)}$ from
Section~\ref{subsec:chl}. The linear term in
\cite[p.~6413]{CHL25} is
\[
 \iota^{(i)}(\mathbf a)(\cdot,t)
 =\sum_{\lambda_m=\lambda'_i}a_m e^{-\lambda_m t}\phi_m
 =e^{-\lambda'_i t}P_i f_{\mathbf a}.
\]
Since $\lambda'_{i-1}<-\delta_i<\lambda'_i$ with $\lambda'_0=-\infty$,
the projection $P^{(i)}$ in \cite[Theorem~4.4]{CHL25} is
\[
 P^{(i)}f=\sum_{\lambda_m<-\delta_i}
 \langle f,\phi_m\rangle\phi_m=P_{<i}f.
\]
Thus $P^{(i)}\iota^{(i)}(\mathbf a)(\cdot,0)=P_{<i}P_i f_{\mathbf a}=0$.
The terminal condition and the asymptotic formula in that theorem yield
\begin{equation}\label{eq:term}
 P_{<i}\bigl(V_{\mathbf a}^{(i)}-V_{\mathbf a}^{(i-1)}\bigr)(0)
 =P_{<i}u_{\mathbf a}^{(i)}(0)=0,
\end{equation}
 \begin{equation}\label{eq: asy}
 \lim_{t\to-\infty}e^{\lambda'_it}P_i
 \bigl(V_{\mathbf a}^{(i)}-V_{\mathbf a}^{(i-1)}\bigr)(t)
 =P_i f_{\mathbf a}.
\end{equation}

By the first estimate in
\cite[p.~6421, proof of Theorem~5.1]{CHL25}, and the exponential
decay of the eigenfunctions proved in \cite{CHL25}, there is $c>0$ such that
\begin{equation}\label{eq:chl-spacetime-decay}
 |V_{\mathbf a}^{(i)}(x,t)|
 \le C|\mathbf a|e^{-\lambda'_it-c|x|}
 \qquad(1\le i\le J,\ t\le0).
\end{equation}
Indeed, $\lambda'_\ell\le\lambda'_i$ for $\ell\le i$.
In particular, $V_{\mathbf 0}=0$.
The same estimate in \cite{CHL25} bounds the parabolic
$C^{2,\theta}$ norms on fixed cylinders for some $0<\theta<1$.
The graphs are uniformly small for small $r$, so interior Schauder
estimates for \eqref{eq:quasilinear} and its spatial derivatives,
together with polynomial volume growth, yield
\begin{equation}\label{eq:chl-partial-decay}
 \|V_{\mathbf a}^{(i)}(t)\|_2+\|V_{\mathbf a}^{(i)}(t)\|_{C^k}
 \le C_k|\mathbf a|e^{-\lambda'_it}
 \qquad(t\le0).
\end{equation}
The constant $C_k$ are uniform in $i$ and $r$.

For $1\le i\le J$, let
\[
 w_i=V_{\mathbf a}^{(i)}-V_{\mathbf b}^{(i)},\qquad
 G_i=\cN(V_{\mathbf a}^{(i)})-\cN(V_{\mathbf b}^{(i)}),\qquad w_0=0, \varepsilon(t)=\|V_{\mathbf a}^{(i)}(t)\|_{C^3}+\|V_{\mathbf b}^{(i)}(t)\|_{C^3}.
\]
Then \eqref{eq:chl-partial-decay} implies
\[
 \varepsilon(t)\le 2C_3r e^{-\lambda'_it},\qquad
 \int_{-\infty}^0\varepsilon(t)\dd t\le\frac{2C_3r}{-\lambda'_J},
 \qquad
 e^{\lambda'_{i+1}t}\|w_i(t)\|_2\longrightarrow0
 \quad(t\to-\infty).
\]
Thus, for small $r$ the estimate \eqref{eq:chl-partial-estimates}
applies to every $w_i$ and yields
\[
 \|w_i(t)\|_2\le Ce^{-\lambda'_it}\|P_{\le i}w_i(0)\|_2
 \qquad(t\le0).
\]

By \eqref{eq:chl-partial-decay} and use $w_0=0$ by definition,
$\lim_{t\to-\infty }e^{\lambda'_it}\|w_{i-1}(t)\|_2=0$.
Summing \eqref{eq: asy} in $i$, we get
\[
 \lim_{t\to-\infty}e^{\lambda'_it}P_iw_i(t)=P_i f_{\mathbf a-\mathbf b}.
\]
Integrating $(e^{\lambda'_it}P_iw_i)'=e^{\lambda'_it}P_iG_i$
and using \eqref{eq:nonlinear-difference}, we obtain
\begin{equation}\label{eq:inte ine}
\begin{aligned}
 \|P_iw_i(0)-P_i f_{\mathbf a-\mathbf b}\|_2
 &\le\int_{-\infty}^0e^{\lambda'_is}\|P_iG_i(s)\|_2\dd s\\
 &\le C\|w_i(0)\|_2\int_{-\infty}^0\varepsilon(s)\dd s
 \le Cr\|w_i(0)\|_2.
\end{aligned}
\end{equation}
On the other hand, we can substract two terminal conditions in \eqref{eq:term} to get
\begin{equation}\label{eq:equ}
    P_{<i}w_i(0)=P_{<i}w_{i-1}(0).
\end{equation}
Applying \eqref{eq:chl-partial-estimates} at $t=0$, together with \eqref{eq:inte ine}, \eqref{eq:equ}, we get
\[
 \|w_i(0)\|_2
 \le C\bigl(\|w_{i-1}(0)\|_2+\|P_i f_{\mathbf a-\mathbf b}\|_2\bigr)
       +Cr\|w_i(0)\|_2.
\]
For small $r$ we absorb the last term and conduct induction from $w_0=0$, this shows
$$\|w_i(0)\|_2\le C|\mathbf a-\mathbf b|$$ 
for all $i$ (note $\|f_{\mathbf a-\mathbf b}\|_2=|\mathbf a-\mathbf b|$ since $\{\phi_i\}_{i=1}^I$ are orthonormal basis for $E_+$).

For $\ell>i$, we have $P_iP_{<\ell}=P_i$. Hence
\[
 P_i\bigl(w_J(0)-w_i(0)\bigr)
 =\sum_{\ell=i+1}^J P_iP_{<\ell}
       \bigl(w_\ell(0)-w_{\ell-1}(0)\bigr)=0 .
\]
Combining $P_iw_J(0)=P_iw_i(0)$ with the preceding estimates, we obtain
\begin{equation}\label{eq:chl-original-parameters}
\begin{aligned}
 \|V_{\mathbf a}(0)-V_{\mathbf b}(0)\|_2&\le C|\mathbf a-\mathbf b|,\\
 \|P_+(V_{\mathbf a}(0)-V_{\mathbf b}(0))-f_{\mathbf a-\mathbf b}\|_2
 &\le Cr|\mathbf a-\mathbf b|.
\end{aligned}
\end{equation}
This proves \eqref{eq:chl-original-parameters}.

Choose $r$ so small that $Cr\le1/2$ in \eqref{eq:chl-original-parameters}.
Fix $h\in E_+$ with $\|h\|_2\le r/2$. We seek $\mathbf a\in\overline B^I_r(0)$
such that $P_+V_{\mathbf a}(0)=h$. Since $\mathbf a\mapsto f_{\mathbf a}$
is a linear isometry of $\R^I$ onto $E_+$, each element of the closed ball
\[
 \overline B_r(E_+):=\{f\in E_+:\|f\|_2\le r\}
\]
has the form $f_{\mathbf a}$ for a unique $\mathbf a\in\overline B^I_r(0)$.
Define
\[
 R:\overline B_r(E_+)\longrightarrow E_+,\qquad
 R(f_{\mathbf a}):=P_+V_{\mathbf a}(0)-f_{\mathbf a}.
\]
Since $V_{\mathbf 0}=0$, we have $R(0)=0$. For $|\mathbf a|,|\mathbf b|\le r$,
\eqref{eq:chl-original-parameters} implies
\[
\begin{aligned}
 \|R(f_{\mathbf a})-R(f_{\mathbf b})\|_2
 &=\|P_+(V_{\mathbf a}(0)-V_{\mathbf b}(0))-f_{\mathbf a-\mathbf b}\|_2\\
 &\le Cr|\mathbf a-\mathbf b|=Cr\|f_{\mathbf a}-f_{\mathbf b}\|_2.
\end{aligned}
\]
Thus $R$ is Lipschitz continuous with Lipschitz constant at most $1/2$.

The equation $P_+V_{\mathbf a}(0)=h$ is equivalent to
$f_{\mathbf a}=\mathcal T_h(f_{\mathbf a})$, where
\[
 \mathcal T_h(f_{\mathbf a}):=h-R(f_{\mathbf a}).
\]
For every $f_{\mathbf a}\in\overline B_r(E_+)$,
\[
 \|\mathcal T_h(f_{\mathbf a})\|_2
 \le \|h\|_2+\|R(f_{\mathbf a})-R(0)\|_2
 \le \frac r2+\frac12\|f_{\mathbf a}\|_2\le r.
\]
Hence $\mathcal T_h$ maps $\overline B_r(E_+)$ into itself. Moreover,
\[
 \|\mathcal T_h(f_{\mathbf a})-\mathcal T_h(f_{\mathbf b})\|_2
 =\|R(f_{\mathbf a})-R(f_{\mathbf b})\|_2
 \le \frac12\|f_{\mathbf a}-f_{\mathbf b}\|_2.
\]
This estimate implies both continuity and the contraction property of $\mathcal T_h$.
Since $\overline B_r(E_+)$ is complete, the contraction mapping theorem yields
a unique fixed point $f_{\mathbf a}$. The corresponding $\mathbf a$ is the unique
parameter in $\overline B^I_r(0)$ satisfying $P_+V_{\mathbf a}(0)=h$.
\end{proof}
Now we show any ancient graphical flow with exponential decaying profile function is the one constructed in \cite{CHL25} up to a time translation.
\begin{theorem}[Identification with the CHL family]
\label{thm:chl-classification-merged}
Assume $I>0$. For $\mathbf a=(a_1,\ldots,a_I)\in B^I_\rho(0)$,
let $V_{\mathbf a}=\sum_{i=1}^J u_{\mathbf a}^{(i)}$ be the height
function of the ancient flow constructed by Choi, Huang, and Lee
\cite[Theorem~4.4]{CHL25} with parameter $\mathbf a$.
Let $u$ be the height function of an ancient mean curvature flow
written as a normal graph over $\Sigma$. Suppose that
\[
 \|u(t)\|_2+\|u(t)\|_{C^3}\le Ce^{\kappa t}
 \qquad(t\le T_0)
\]
for some $\kappa>0$. Then there exist $T\le T_0$ and
$\mathbf a\in B^I_\rho(0)$ such that
\[
 u(x,T+t)=V_{\mathbf a}(x,t),\qquad x\in\Sigma,\quad t\le0.
\]
\end{theorem}

\begin{proof}
We match the projections of $u(T)$ and $V_{\mathbf a}(0)$
and apply \eqref{eq:chl-partial-estimates} with $i=J$.
For sufficiently negative $T$, the graph equation is uniformly
parabolic on $(-\infty,T]$. The uniform $C^3$ bound and
\eqref{eq:quasilinear} bound $u_t$ and $\nabla u_t$. Thus $u$ and
$\nabla u$ are uniformly H\"older continuous in the parabolic metric.
Interior Schauder estimates on fixed cylinders give uniform bounds on
all spatial derivatives. Applying \eqref{eq:local-L2-estimate} to
the linear equation for $u$ obtained from
\eqref{eq:reminder diff} with $v=0$, we obtain
\[
 \|u(T+t)\|_{C^k}\le C_k e^{\kappa(T+t)}
 \qquad(t\le0).
\]

Choose $r>0$ as in Lemma~\ref{lem:chl-parameter-estimates}.
For every $|\mathbf a|\le r$, the assumed decay of $u$ and
\eqref{eq:chl-partial-decay} imply
\[
 \varepsilon(t):=\|u(T+t)\|_{C^3}+\|V_{\mathbf a}(t)\|_{C^3}
 \le C e^{\kappa(T+t)}+C_3r e^{-\lambda'_Jt}.
\]
By first taking $r$ small and then taking $T\le T_0$ sufficiently
negative, we ensure that
\[
 \sup_{t\le0}\varepsilon(t)\le\varepsilon_*,
 \qquad \int_{-\infty}^0\varepsilon(t)\dd t\le1,\qquad
 \|P_+u(T)\|_2\le r/2.
\]
We apply Lemma~\ref{lem:chl-parameter-estimates} with $h=P_+u(T)\in E_+$
to obtain the unique $\mathbf a\in\overline B^I_r(0)$ such that
\[
 P_+V_{\mathbf a}(0)=P_+u(T).
\]
Let $w(t)=u(T+t)-V_{\mathbf a}(t)$.
Both solutions satisfy the decay hypothesis of the remark following
Proposition~\ref{prop:positive-dominance} with
$\delta=\min\{\kappa,-\lambda'_J\}>0$.
Since $\lambda'_{J+1}=0$, the remaining limit condition is simply
$\|w(t)\|_2\to0$ as $t\to-\infty$. Thus
\eqref{eq:chl-partial-estimates} with $i=J$ yields
\[
 \|w(t)\|_2\le Ce^{-\lambda'_Jt}\|P_+w(0)\|_2=0
 \qquad(t\le0).
\]
This proves the theorem.
\end{proof}

\subsection{Proof of the main theorem}
Now, we can finish the proof of Theorem \ref{thm:main}.
\begin{proof}[Proof of Theorem~\ref{thm:main}]
Assertion \textup{(1)} follows from Lemma~\ref{lem:thinness} and Proposition~\ref{prop:global-graph}.
Proposition~\ref{prop:integrable-graph-norms}
provides $\|u(t)\|_2\to0$ and
$\int_{-\infty}^T\|u(t)\|_{C^3}\dd t<\infty$.
Assertion \textup{(2)} follows from Corollary~\ref{cor:merged-exponential}.
For $I>0$, we apply Theorem~\ref{thm:chl-classification-merged}
to $u$ to obtain \eqref{eq:main-classification}.
\end{proof}

\begin{remark}
Conversely, if $I>0$, every CHL flow
$\{\Graph_\Sigma V_{\mathbf a}(t)\}_{t\le0}$ with sufficiently small
$\mathbf a$ satisfies \eqref{eq:intro-integral}.
Indeed, \eqref{eq:chl-spacetime-decay} with $i=J$
and polynomial volume growth imply
\[
 \int_{-\infty}^0\|V_{\mathbf a}(t)\|_1\dd t
 \le C|\mathbf a|\int_{-\infty}^0e^{-\lambda'_Jt}\dd t
       \int_\Sigma e^{-c|x|}\dd\mu_\Sigma(x)<\infty.
\]
The bounded graph Jacobians imply finiteness of the geometric distance
integral, as in \eqref{eq:distance-L1-equivalence}.
For $I=0$ the stationary flow $M_t=\Sigma$ clearly satisfies \eqref{eq:intro-integral}.
\end{remark}

{\bf Acknowledgement} The author is grateful for Professor Kyeongsu Choi for many helpful discussions. Part of the paper was conducted when the author was a postdoctoral at Korea Institute for Advanced Study. He would like to thank KIAS for the support in the past. The Author is supported NSFC (KT120046) and the Starting Fund of NJUST (AE89991/481).

{\bf Use of AI} The author finished the classification under the assumption $\lim_{t\to-\infty}R(t)/\sqrt{-t}=\infty$ in a previous draft by using pseudo-locality properties of MCF (see \cite{INS19}). ChatGPT Astra 6.2 dropped this condition by using clearing-out estimate to establish entire graphicality in Section \ref{sec:thinness}. The author take full responsibility for the paper.

\bigskip

\bibliographystyle{abbrv}
\bibliography{ref}

\end{document}